\documentclass[11pt, reqno]{amsart}
\usepackage{amssymb}
\usepackage{amsfonts}
\usepackage{xcolor}
\usepackage{hyperref}
\usepackage{amsaddr}
\usepackage{tikz}

\newtheorem{theorem}{Theorem}[section]
\newtheorem{proposition}[theorem]{Proposition}

\newtheorem{corollary}[theorem]{Corollary}

\theoremstyle{definition}

\newtheorem{example}[theorem]{Example}

\theoremstyle{remark}
\newtheorem{remark}[theorem]{Remark}

\newcommand{\Lah}{L}
\DeclareMathOperator{\dg}{dg}
\newcommand{\qbin}[2]{\genfrac{[}{]}{0pt}{}{#1}{#2}_q}

\newcommand{\rboard}[4]{%
  \foreach \len [count=\r from 0] in {#4} {%
    \ifnum\len>0
    \foreach \c in {1,...,\len} {%
      \draw[gray!70, fill=gray!8] ({#1+(\c-1)*#3},{#2-\r*#3}) rectangle ++(#3,-#3);
    }\fi
  }%
}
\newcommand{\rrook}[5]{%
  \fill[orange!80!black] ({#1+(#5-0.5)*#3},{#2-(#4+0.5)*#3}) circle ({0.3*#3});
}
\newcommand{\rcell}[6]{%
  \draw[#6] ({#1+(#5-1)*#3},{#2-#4*#3}) rectangle ++(#3,-#3);
}
\begin{document}

\title{Rook interpretations of the Lah numbers}

\author[M.~Brneti\'{c}, V.~Kr\v{c}adinac, T.~Pisanski, M.~Vojvodi\'{c}, and M.~Zwicker]{Mislav Brneti\'{c}$^1$, Vedran Kr\v{c}adinac$^1$,
Toma\v{z} Pisanski$^{2,3}$, Matej Vojvodi\'{c}$^1$, and Marko Zwicker$^1$}

\address{$^1$University of Zagreb Faculty of Science, Department of Mathematics, Bijeni\v{c}ka cesta~30, 10000~Zagreb, Croatia}
\address{$^2$University of Primorska, UP FAMNIT, Glagolja\v{s}ka 8, 6000 Koper, Slovenia}
\address{$^3$University of Primorska, UP IAM, Muzejski trg 2, 6000 Koper, Slovenia}

\email{mislav.brnetic@gmail.com}
\email{vedran.krcadinac@math.hr}
\email{tomaz.pisanski@upr.si}
\email{matej.vojvodic@mnm.hr}
\email{marko.zwicker@gmail.com}



\date{December 4, 2026}

\begin{abstract}
The Stirling numbers of the first and second kinds have
well-known interpretations in terms of placements of weak
and ordinary rooks on staircase boards, respectively.
We give five proofs that the Lah numbers count placements
of non-attacking rooks on a double staircase board. One of
the proofs recovers another rook interpretation on a rectangular
board. We also consider $m$-fold staircases, relating their
rook numbers to matrix products of Stirling numbers, and
show that both rook interpretations of the Lah numbers
extend to their $q$-analogues.
\end{abstract}

\maketitle

\section{Introduction}

In 1954 and 1955 the Slovenian actuary and mathematician Ivo Lah
(1896--1979) introduced the numbers now named after him
\cite{Lah1954,Lah1955}. In their unsigned form, they are the coefficients
that express rising factorials $x^{\overline{n}} = x(x+1)\cdots(x+n-1)$ in terms of
falling factorials $x^{\underline{k}}=x(x-1)\cdots(x-k+1)$
(in the notation of~\cite{GKP}):
\begin{equation}\label{eq:lah}
  x^{\overline{n}} = \sum_{k=1}^{n}\Lah(n,k)\,x^{\underline{k}}.
\end{equation}
Riordan \cite{Riordan} called these coefficients \emph{Lah numbers}.
They count partitions of $[n]=\{1,\dots,n\}$ into
$k$ nonempty linearly ordered blocks (lists) and
are given by the formula
\begin{equation}\label{eq:lahformula}
  \Lah(n,k)=\frac{n!}{k!}\binom{n-1}{k-1}
\end{equation}
(see, e.g., \cite{PetkovsekPisanski}).

Rook theory, initiated by Kaplansky and Riordan \cite{KaplanskyRiordan}, interprets
many classical numbers in terms of placements of non-attacking rooks.
Two textbook examples are the Stirling numbers of the second kind and the unsigned
Stirling numbers of the first kind. A \emph{Ferrers board} $\dg(b_1,\ldots,b_n)$ is a
left-justified array of unit cells with integer row lengths
$b_1\ge\cdots\ge b_n\ge 0$ from top to bottom (see~\cite{GJW} or
\cite[Chapter~2]{Stanley}; the notation $\dg$ follows~\cite{Loehr}).
We allow rows of length zero.

Let $\Delta_n$ denote the staircase board $\dg(n-1,n-2,\dots,1,0)$. Then the
Stirling numbers of the second kind satisfy $S(n,k)=r_{n-k}(\Delta_n)$
\cite[Thm.~2.63]{Loehr}, where $r_j(B)$ is the number of placements of $j$
non-attacking rooks on the board~$B$. Loehr~\cite{Loehr} also introduces
the \emph{weak rook}, a piece that attacks along its row but not along its column.
The unsigned Stirling numbers of the first kind are then $c(n,k)=w_{n-k}(\Delta_n)$,
where $w_j(B)$ counts placements of $j$ non-attacking weak rooks on $B$
\cite[Def.~2.65 and Thm.~2.66]{Loehr}.

To complete the picture with the Lah numbers, we retain ordinary rooks
but double the length of each row of the staircase, obtaining the
\emph{double staircase}~\cite{Deb}:
\[
\Delta_n^2=\dg\bigl(2(n-1),2(n-2),\dots,2,0\bigr).
\]

\begin{theorem}\label{thm:main}
$\Lah(n,k)=r_{n-k}(\Delta_n^2)$, for $1\le k\le n$.
\end{theorem}

Theorem~\ref{thm:main} is a special case of an observation
of Schlosser and Yoo \cite[Remark~16]{SchlosserYoo}, for $q=1$.
In Section~\ref{sec:main} we give five proofs, using a recurrence,
two applications of the rook factorization theorem, and two bijections. We also recover
a rook interpretation of the Lah numbers on a rectangular board.
In Section~\ref{sec:mfold} we consider ordinary
and weak rooks on $m$-fold staircases, relating the resulting numbers to
generalized Stirling numbers and matrix products of Stirling numbers.
Finally, in Section~\ref{sec:q} we revisit the corresponding rook
interpretations of the $q$-Lah numbers of Garsia and Remmel
\cite{GR1980,GR1986,SchlosserYoo}.

\begin{remark}\label{rem:notation}
In the notation introduced by Karamata~\cite[p.~164]{Karamata} and
advocated by Knuth~\cite{Knuth1992} (see also~\cite{GKP}), the unsigned
Stirling numbers of the first and second kinds are written
$\left[{n\atop k}\right]=c(n,k)$ and $\left\{{n\atop k}\right\}=S(n,k)$.
Petkov\v{s}ek and Pisanski~\cite{PetkovsekPisanski} extended this notation
to the unsigned Lah numbers, writing
$\left\lfloor{n\atop k}\right\rfloor=\Lah(n,k)$.\footnote{Karamata and Lah
met in Paris in June 1937: they were two of the six representatives of the
Kingdom of Yugoslavia at the 11th International Congress of Actuaries, where
Lah presented three papers~\cite{Martelanc}; see
also~\cite[p.~424]{PetkovsekPisanski}.}
We keep the notation $c(n,k)$, $S(n,k)$ and $\Lah(n,k)$, since square
brackets are used for Gaussian binomial coefficients in Section~\ref{sec:q}.
\end{remark}

\section{Five proofs}\label{sec:main}

\subsection{A proof by a recurrence}\label{subsec:rec}

Loehr~\cite{Loehr} establishes the rook interpretations of the
Stirling numbers by showing that $r_{n-k}(\Delta_n)$
and $w_{n-k}(\Delta_n)$ satisfy the respective recurrences
and boundary conditions
\[
S(n+1,k)=S(n,k-1)+k\, S(n,k),\qquad S(n,0)=0,\quad S(n,n)=1
\]
and
\[
c(n+1,k)=c(n,k-1)+n\, c(n,k),\qquad c(n,0)=0,\quad c(n,n)=1,
\]
for $1\le k\le n$.

The same approach works for the Lah numbers, which satisfy
\[
\Lah(n+1,k)=\Lah(n,k-1)+(n+k)\,\Lah(n,k),\qquad \Lah(n,0)=0,\quad \Lah(n,n)=1
\]
(see \cite{PetkovsekPisanski}). Let $R(n,k)=r_{n-k}(\Delta_n^2)$.
Since $\Delta_n^2$ has only $n-1$ nonempty rows, $R(n,0)=0$, while the empty
placement gives $R(n,n)=1$. We also set $\Lah(n,k)=R(n,k)=0$ for $k>n$,
so that the recurrence below also covers the case $k=n+1$. To place $n+1-k$ rooks on $\Delta_{n+1}^2$,
distinguish two cases. If the top row is empty, there are $R(n,k-1)$
placements. Otherwise, place $n-k$ rooks on $\Delta_n^2$,
leaving $2n-(n-k)=n+k$ available cells in the top row.
Thus,
\[
R(n+1,k)=R(n,k-1)+(n+k)R(n,k).
\]
Since $\Lah(n,k)$ and $R(n,k)$ satisfy the same recurrence
and boundary conditions, they are equal.

\subsection{Proofs by the factorization theorem}\label{subsec:fact}

A powerful tool in rook theory is the factorization theorem
of Goldman, Joichi and White~\cite{GJW}.

\begin{theorem}[\cite{GJW}]\label{thm:gjw}
Let $B$ be the Ferrers board $\dg(b_1,\ldots,b_n)$. Then
\[
  \sum_{k=0}^{n} r_{n-k}(B)\,x^{\underline{k}}
  =\prod_{i=1}^{n}\bigl(x+b_i-n+i\bigr).
\]
\end{theorem}

For the double staircase $\Delta_n^2$, put $b_i=2(n-i)$,
$i=1,\ldots,n$. Theorem~\ref{thm:gjw} gives
\[
  \sum_{k=0}^{n} r_{n-k}(\Delta_n^2)\,x^{\underline{k}}
  =\prod_{i=1}^{n}(x+n-i)=x^{\overline{n}}.
\]
Comparing coefficients of the falling factorials
in~\eqref{eq:lah} proves Theorem~\ref{thm:main}.

The factorization theorem yields another proof.
Two boards $B$ and $B'$ are \emph{rook equivalent}
if $r_k(B)=r_k(B')$ for all $k\ge 0$~\cite{GJW}.
By Theorem~\ref{thm:gjw}, two Ferrers boards
$\dg(b_1,\ldots,b_n)$ and $\dg(b'_1,\ldots,b'_n)$
are rook equivalent if and only if the multisets
\[
  \{b_i-n+i\mid i=1,\ldots,n\}\quad\text{and}\quad
  \{b'_i-n+i\mid i=1,\ldots,n\}
\]
coincide.
For both the double staircase $\Delta_n^2$ and the
rectangular $n\times(n-1)$ board, the multiset is
$\{0,1,\ldots,n-1\}$. Hence the two boards are
rook equivalent.

A placement of $n-k$ non-attacking rooks on the rectangle
leaves $k$ rows and $k-1$ columns empty. After choosing
these, the rooks form a permutation matrix on the
remaining $(n-k)\times(n-k)$ square. The number of
placements is therefore
\[
  \binom{n}{k}\binom{n-1}{k-1}(n-k)!
  =\frac{n!}{k!}\binom{n-1}{k-1}.
\]
By~\eqref{eq:lahformula}, this proves
Theorem~\ref{thm:main} and the following corollary.

\begin{corollary}
The Lah number $\Lah(n,k)$ counts the placements of $n-k$
non-attacking rooks on the rectangular $n\times(n-1)$
board, for $1\le k\le n$.
\end{corollary}

The rectangular board is known in rook theory as the \emph{Laguerre board},
and its rook interpretation of the Lah numbers, including a $q$-analogue,
is due to Garsia and Remmel \cite[Section~3.3]{GR1986}.

\subsection{Bijective proofs}

Loehr \cite[Remark 2.64]{Loehr} sketches a bijection between
placements of $n-k$ non-attacking rooks on $\Delta_n$ and
partitions of $[n]$ into $k$ blocks, the usual combinatorial
interpretation of $S(n,k)$. Label the rows of $\Delta_n$ from
bottom to top and the columns from left to right. A rook
in row $i$ and column $j$ indicates that $j$ immediately
precedes $i$ in a block whose elements are arranged in
increasing order. The empty rows correspond to the smallest
elements of the blocks.

We extend this bijection to partitions into linearly ordered
blocks by replacing each column $j$ of $\Delta_n$ with two
columns $j_L$ and $j_R$, thus obtaining the double staircase
$\Delta_n^2$. Given a rook placement, process the rows in
increasing order. If row $i$ is empty, start a new list
consisting of $i$. If it contains a rook in column $j_L$ or $j_R$, insert $i$
immediately to the left or to the right of~$j$, respectively.

At each step, the unused columns corresponding to the
elements already processed are in one-to-one correspondence
with the insertion positions in the lists. Indeed, a gap between
consecutive elements $a$ and $b$ corresponds to $a_R$ if $a>b$
and to $b_L$ if $a<b$, since the larger element was inserted later.
The gaps at the ends of a list correspond to the left column of
its first element and the right column of its last element.
The construction can be reversed by removing the elements
in decreasing order. Thus, placements of $n-k$ non-attacking
rooks on $\Delta_n^2$ correspond bijectively to partitions
of $[n]$ into $k$ lists, the usual combinatorial interpretation
of $\Lah(n,k)$. This is a bijective proof of Theorem~\ref{thm:main}.

This bijection can also be interpreted in terms of Cartesian
trees, introduced by Vuillemin \cite{Vuillemin}. A rook in
row $i$ and column $j_L$ or $j_R$ indicates that~$i$ is the
left or right child of $j$, respectively. In this way, a
rook placement determines a forest of increasingly labelled
binary trees~\cite[Section~1.5]{Stanley}. An inorder
traversal~\cite[Section~2.3.1]{Knuth1997} of each tree yields
the corresponding list. For placements with one rook in every
nonempty row, the same tree construction appears in Deb
\cite[Section~3.1]{Deb}, who describes it as a special case
of a bijection of Tewari~\cite{Tewari}.

\begin{figure}[ht]
\centering
\begin{tikzpicture}
  \def\s{0.4}
  \foreach \x/\lab/\res in
     {0/{row 2: no rook}/{$(1)\,(2)$},
      4.6/{row 3: column $2_R$}/{$(1)\,(2\,3)$},
      9.2/{row 4: column $1_R$}/{$(1\,4)\,(2\,3)$}} {
    \rboard{\x}{0}{\s}{6,4,2}
    \foreach \j in {1,2,3} {
      \node[font=\scriptsize] at ({\x+(2*\j-1.5)*\s},0.22) {$\j_L$};
      \node[font=\scriptsize] at ({\x+(2*\j-0.5)*\s},0.22) {$\j_R$};
    }
    \node[anchor=west] at (\x,-1.55) {\small \lab};
    \node[anchor=west] at (\x,-2.05) {\res};
  }
  \rrook{4.6}{0}{\s}{1}{4}
  \rrook{9.2}{0}{\s}{1}{4}
  \rrook{9.2}{0}{\s}{0}{2}
\end{tikzpicture}
\caption{The first bijection for $n=4$. The column labels determine
where each element is inserted.}
\label{fig:insertion-n4}
\end{figure}
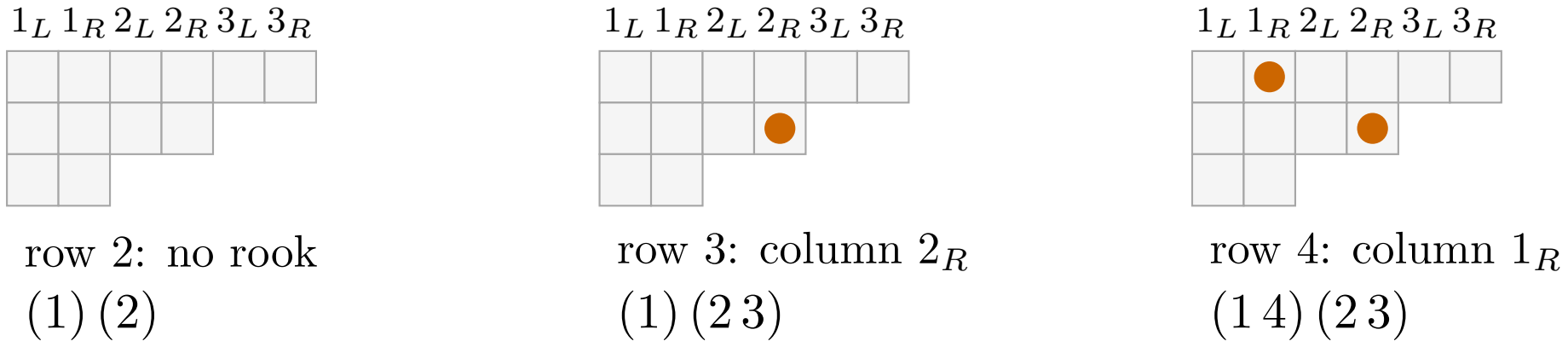

\begin{example}
Figure~\ref{fig:insertion-n4} illustrates the first bijection for $n=4$.
Row $2$ is empty, giving $(1)\,(2)$. The rook in row $3$ and column $2_R$
places $3$ immediately to the right of $2$, giving $(1)\,(2\,3)$.
The rook in row $4$ and column $1_R$ places $4$ immediately to the right
of $1$, giving $(1\,4)\,(2\,3)$.
\end{example}

A bijective realization of the recurrence from Subsection~\ref{subsec:rec}
can be obtained by a similar insertion principle.
Given a rook placement on $\Delta_n^2$, process the rows
in increasing order, as before. If row $i$ is empty,
start a new list consisting of $i$. Otherwise, insert $i$
into one of the existing lists according to the following rule.

Suppose the first $i-1$ rows contain $t$ rooks and the
elements $1,\dots,i-1$ have been arranged into $m=i-1-t$
lists. There are $i-1$ insertion positions immediately
before an element, and $m$ positions at the ends of the
lists. Order the former by increasing labels of the elements they precede and
the latter by the smallest elements of the lists, with
the former preceding the latter. The total number of
insertion positions is
\[
  (i-1)+m=2(i-1)-t,
\]
which is also the number of free cells in row $i$, i.e.,
cells not attacked by rooks in the preceding rows.
If the rook in row $i$ occupies the $s$-th free cell
from the left, insert $i$ into the $s$-th position.

Since the choices at each step are in one-to-one
correspondence, this defines another bijection between
placements of $n-k$ non-attacking rooks on $\Delta_n^2$
and partitions of $[n]$ into $k$ lists, giving a second
bijective proof of Theorem~\ref{thm:main}.

\begin{figure}[ht]
\centering
\begin{tikzpicture}
  \def\s{0.4}
  \foreach \x/\lab/\res in
     {0/{row 2: no rook}/{$(1)\,(2)$},
      4.6/{row 3: 4th free cell}/{$(1)\,(2\,3)$},
      9.2/{row 4: 2nd free cell}/{$(1)\,(4\,2\,3)$}} {
    \rboard{\x}{0}{\s}{6,4,2}
    \node[anchor=west] at (\x,-1.55) {\small \lab};
    \node[anchor=west] at (\x,-2.05) {\res};
  }
  \foreach \c in {1,2} {\rcell{0}{0}{\s}{2}{\c}{blue!70, fill=blue!15}}
  \foreach \c in {1,...,4} {\rcell{4.6}{0}{\s}{1}{\c}{blue!70, fill=blue!15}}
  \foreach \c in {1,2,3,5,6} {\rcell{9.2}{0}{\s}{0}{\c}{blue!70, fill=blue!15}}
  \rcell{9.2}{0}{\s}{0}{4}{red!60, fill=red!15}
  \rrook{4.6}{0}{\s}{1}{4}
  \rrook{9.2}{0}{\s}{1}{4}
  \rrook{9.2}{0}{\s}{0}{2}
\end{tikzpicture}
\caption{The second bijection for $n=4$. The current row is blue, and the cell
attacked by a lower rook is red. Two rooks give $4-2=2$ lists.}
\label{fig:n4}
\end{figure}
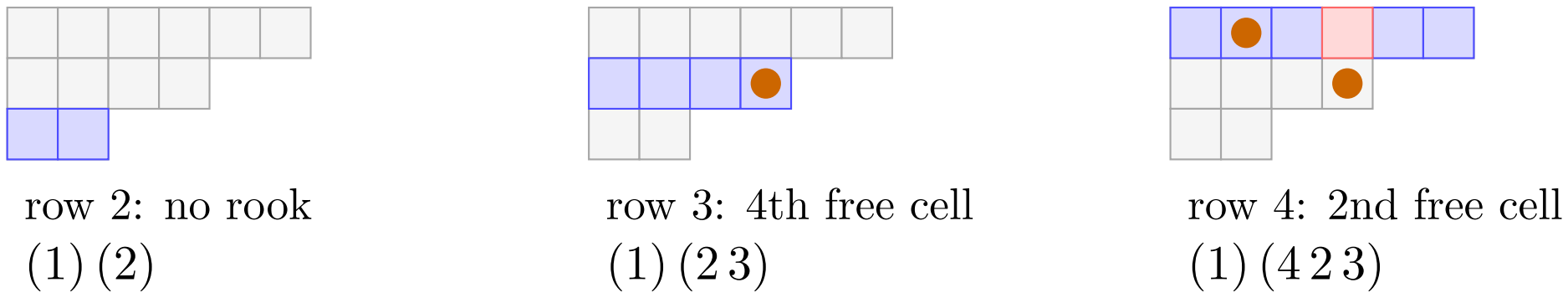

\begin{example}
Figure~\ref{fig:n4} shows the second bijection for $n=4$. Row $2$ is empty, which
gives $(1)\,(2)$. In row $3$ the four slots are ``before $1$'', ``before $2$'',
``end of $(1)$'' and ``end of $(2)$''. The rook in the fourth cell gives
$(1)\,(2\,3)$. In row $4$ the column of that rook is blocked, so the free cells
$1,2,3,5,6$ correspond to ``before $1$'', ``before $2$'', ``before $3$'',
``end of $(1)$'' and ``end of $(2\,3)$''. The rook in cell $2$ gives
$(1)\,(4\,2\,3)$. Figures~\ref{fig:insertion-n4} and~\ref{fig:n4} show the
same rook placement, which corresponds to $(1\,4)\,(2\,3)$ under the first
bijection and to $(1)\,(4\,2\,3)$ under the second.
\end{example}

\section{Weak rooks and \texorpdfstring{$m$}{m}-fold staircases}\label{sec:mfold}

For $m\ge1$ let $\Delta_n^m=\dg\bigl(m(n-1),m(n-2),\dots,m,0\bigr)$ be the
staircase with every row multiplied by $m$. Thus $\Delta_n^1=\Delta_n$.

\begin{proposition}\label{prop:weak}
For $1\le k\le n$ and $m\ge 1$,
\[
  w_{n-k}(\Delta_n^m)=m^{\,n-k}\,c(n,k).
\]
In particular, $w_{n-k}(\Delta_n^2)=2^{n-k}c(n,k)$.
\end{proposition}

\begin{proof}
Collapsing each group of $m$ columns of $\Delta_n^m$
into a single column gives a placement of $n-k$ weak
rooks on $\Delta_n$. Each such placement has exactly
$m^{n-k}$ preimages, since the column of each weak rook
can be chosen independently.
\end{proof}

\begin{proposition}\label{prop:mfold}
For $m\ge1$,
\[
  \sum_{k=1}^{n} r_{n-k}(\Delta_n^m)\,x^{\underline{k}}
  =\prod_{i=1}^{n}\bigl(x+(m-1)(n-i)\bigr).
\]
\end{proposition}

\begin{proof}
Put $b_i=m(n-i)$ in Theorem~\ref{thm:gjw} and note that
$b_i-n+i=(m-1)(n-i)$.
\end{proof}

For $m=1$ and $m=2$ this gives the Stirling numbers of the second kind and the
Lah numbers, respectively. In general, $r_{n-k}(\Delta_n^m)$ is the connection
coefficient $S(n,k;1-m,1,0)$ in the unified scheme of Hsu and Shiue \cite{HsuShiue}.
The rook numbers of $m$-fold staircases are also related to the matrix products
studied in \cite{KKR21}.

\begin{corollary}\label{cor:mfold-product}
For $m\ge1$ and $1\le k\le n$,
\[
  r_{n-k}(\Delta_n^m)
  =\sum_{j=k}^{n}(m-1)^{n-j}\,c(n,j)\,S(j,k),
\]
where $0^0=1$.
\end{corollary}

\begin{proof}
By Proposition~\ref{prop:mfold} and the expansion of rising factorials
in powers,
\[
  \sum_{k=1}^{n}r_{n-k}(\Delta_n^m)\,x^{\underline{k}}
  =\sum_{j=1}^{n}(m-1)^{n-j}c(n,j)x^j.
\]
Substitute $x^j=\sum_{k=1}^{j}S(j,k)x^{\underline{k}}$
and compare coefficients of the falling factorials.
\end{proof}

By Proposition~\ref{prop:weak}, for $m\ge2$ this identity can be written as
\[
  r_{n-k}(\Delta_n^m)
  =\sum_{j=k}^{n}w_{n-j}(\Delta_n^{m-1})\,r_{j-k}(\Delta_j).
\]
Thus the matrix of rook numbers of the $m$-fold staircases is the product
of the matrix of weak rook numbers of the $(m-1)$-fold staircases and the
Stirling matrix of the second kind (with entries indexed by $n$, $k$ as above).
For $m=2$ we recover the product of the two unsigned Stirling matrices
that gives the Lah matrix \cite[Eq.~(3)]{KKR21}. The interpretation
of this case in terms of pairs of weak and ordinary rook placements
was given by Gonzales \cite[Cor.~3]{Gonzales}, who also studied its
$q$-analogue.

The second bijective proof above adapts directly to $\Delta_n^m$: element
$i$ may be inserted immediately before each earlier element in any of
$m-1$ distinguishable ways, or at the end of a list. Indeed, if the first
$i-1$ rows contain $t$ rooks, both the number of free cells in row $i$
and the number of insertion choices are $m(i-1)-t$.
As before, an empty row starts a new list.
Regard the $m-1$ distinguishable ways as colours assigned to $i$.
Recall that an element of a list is a \emph{right-to-left minimum} if it is
smaller than every element to its right.
An element is a right-to-left minimum of its final list if and only if
it started a new list or was inserted at the end of one.
The resulting objects are partitions into $k$ lists in which each element
that is not a right-to-left minimum has one of $m-1$ colours, and the
right-to-left minima are uncoloured.

This interpretation gives a bijective proof of Corollary~\ref{cor:mfold-product}.
Split each list immediately after each of its right-to-left minima and
interpret the resulting sublists as cycles of a permutation, written with
their smallest elements last. If there are $j$ cycles in total, the original
lists induce a partition of the cycles into $k$ blocks. Conversely, order
the cycles in each block by increasing minima and concatenate them to
recover the lists. There are $c(n,j)$ permutations, $(m-1)^{n-j}$ ways
to colour the non-minimal elements of their cycles, and $S(j,k)$ partitions
of the cycles into blocks.

\section{The \texorpdfstring{$q$}{q}-analogue}\label{sec:q}

Garsia and Remmel \cite{GR1980} introduced $q$-Lah numbers and
interpreted them by $q$-counting partitions into lists (Laguerre
configurations). They proved \cite[Eq.~(2.16)]{GR1980}
\begin{equation}\label{eq:GRlah}
  \Lah(n,k;q)=q^{k(k-1)}\qbin{n-1}{k-1}\frac{[n]_q!}{[k]_q!},
\end{equation}
where $[x]_q=(1-q^x)/(1-q)$, $[n]_q!=[1]_q\cdots[n]_q$, and
$\qbin{n}{k}$ is the Gaussian binomial coefficient
(see, e.g., \cite[Chapter~3]{Andrews}). Their $q$-analogue
of \eqref{eq:lah} is
\begin{equation}\label{eq:GRconn}
  \sum_{k=1}^{n} \Lah(n,k;q)\prod_{j=0}^{k-1}[x-j]_q
  =\prod_{j=0}^{n-1}[x+j]_q
\end{equation}
(see \cite[Eq.~(2.2)]{GR1980}).

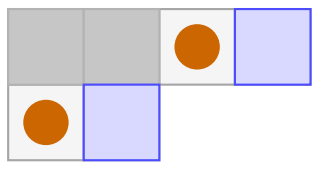
\begin{figure}[ht]
\centering
\begin{tikzpicture}
  \def\s{0.5}
  \rboard{0}{0}{\s}{4,2,0}
  \rcell{0}{0}{\s}{0}{1}{gray!60, fill=gray!45}
  \rcell{0}{0}{\s}{0}{2}{gray!60, fill=gray!45}
  \rcell{0}{0}{\s}{0}{4}{blue!70, fill=blue!15}
  \rcell{0}{0}{\s}{1}{2}{blue!70, fill=blue!15}
  \rrook{0}{0}{\s}{0}{3}
  \rrook{0}{0}{\s}{1}{1}
  \node[anchor=west, align=left] at (2.3,-0.5)
    {\small cancelled cells in gray, uncancelled cells in blue;\\
     \small $\operatorname{inv}(P)=2$};
\end{tikzpicture}
\caption{A placement on $\Delta_3^2$ contributing $q^2$ to $r_2(\Delta_3^2;q)$.}
\label{fig:q}
\end{figure}

Garsia and Remmel later introduced $q$-rook numbers \cite{GR1986}.
Given a placement $P$ of non-attacking rooks on a Ferrers board $B$,
each rook cancels the cells to its left in its row and above it in its
column. Let $\operatorname{inv}(P)$ be the number of cells neither
occupied nor cancelled (see Figure~\ref{fig:q}). The $q$-rook numbers
are defined by
\[
  r_j(B;q)=\sum_P q^{\operatorname{inv}(P)},
\]
where the sum is over placements of $j$ non-attacking rooks on $B$.
Clearly, $r_j(B;1)=r_j(B)$.

The $q$-analogue of Theorem~\ref{thm:gjw}, due to Garsia and Remmel
\cite[p.~255, Eq.~(1.3)]{GR1986}, states that for a Ferrers board $B=\dg(b_1,\ldots,b_n)$,
\begin{equation}\label{eq:qfact}
  \sum_{k=0}^{n} r_{n-k}(B;q)\prod_{j=0}^{k-1}[x-j]_q
  =\prod_{i=1}^{n}[x+b_i-n+i]_q.
\end{equation}

\begin{theorem}[\cite{GR1986,SchlosserYoo}]\label{thm:q}
For $1\le k\le n$, the $q$-rook numbers $r_{n-k}(B;q)$ of both the
double staircase $\Delta_n^2$ and the rectangular $n\times(n-1)$ board
are equal to $\Lah(n,k;q)$.
\end{theorem}

\begin{proof}
For both boards the multiset $\{b_i-n+i\mid i=1,\ldots,n\}$ is
$\{0,1,\ldots,n-1\}$, as in Subsection~\ref{subsec:fact}. Thus the right-hand side
of \eqref{eq:qfact} agrees with that of \eqref{eq:GRconn}. Comparing
coefficients in the basis $\prod_{j=0}^{k-1}[x-j]_q$ of polynomials
in $q^x$ over $\mathbb{Q}(q)$ proves the claim.
\end{proof}

Thus the two boards are not only rook equivalent, but also $q$-rook
equivalent, illustrating a general result of Garsia and Remmel
\cite[p.~257]{GR1986}. Moreover, rewriting \eqref{eq:GRlah} as
\[
  \Lah(n,k;q)=q^{k(k-1)}\qbin{n}{k}\qbin{n-1}{k-1}[n-k]_q!
\]
gives a $q$-analogue of our count of rook placements on the rectangle,
as in \cite[Thm.~3.3]{GR1986}.

\section*{Concluding remarks}

This paper grew out of a problem posed in a test for the Combinatorics
course at the University of Zagreb in November 2026. The students were
asked to prove Theorem~\ref{thm:main} and came up with several different
proofs, some of which were quite unexpected.

The paper was written on the occasion of the 130th anniversary
of Ivo Lah's birth, marked in 2026 by an exhibition on his life
and work in Ljubljana and in Koper.

\subsubsection*{Use of artificial intelligence}

The large language models Claude (Anthropic) and ChatGPT (OpenAI) were used in
exploring some of the ideas presented in this paper, as well
as in preparing and editing the manuscript. The authors take
full responsibility for its contents.

\subsubsection*{Acknowledgments}
Vedran Kr\v{c}adinac is partially supported by the European Union -- NextGenerationEU
through the National Recovery and Resilience Plan 2021-2026 Institutional grants of
University of Zagreb Faculty of Science (IK IA 1.1.3 Impact4Math).
The work of Toma\v{z} Pisanski is supported in part by the Slovenian Research and Innovation Agency
(research program P1-0294 and research project N1-0481).

\end{document}